\documentclass[12pt]{article}
\usepackage{amsthm}
\usepackage{amsmath}
\usepackage{cite}
\usepackage{tikz}
\usetikzlibrary{arrows}
\usepackage{amssymb}
\usepackage{enumerate}
\usepackage[margin=1.3in]{geometry}

\usepackage{float}

\newtheorem{theorem}{Theorem}[section]

\newtheorem{proposition}[theorem]{Proposition}

\newtheorem{lemma}[theorem]{Lemma}

\newtheorem{example}[theorem]{Example}

\newtheorem{question}[theorem]{Question}

\newtheorem{mainthm}{Theorem}

\include{epsf}
\makeatletter
\newcommand*{\rom}[1]{\expandafter\@slowromancap\romannumeral #1@}
\makeatother

\begin{document}

\title{Prime Fano fourfolds having a torus action with a fixed component of dimension at least two}
\author{Nicholas Lindsay}
\maketitle

\begin{abstract} We classify prime Fano $4$-folds having a torus action with a fixed component of dimension at least $2$. The actions appearing largely coincide with the semi-free actions classified recently by the author, with two additional cases: An infinite family of linear actions on projective space and an unrealized case with Fano index $1$. On top of existing methods we use some additional ingredients specific to the algebraic setting, including an analysis of invariant divisors using the weak Lefschetz theorem, yielding an inequality for the Fano index of $X$, and a certain restriction imposed by the Bialynicki-Birula decomposition for prime Fano's. 
\end{abstract}

\tableofcontents

\section{Introduction}

Throughout, dimensions and the ground field are complex. For a smooth, complex, Fano $4$-fold $X$ let $\iota(X)$ denote the Fano index and let $d = \frac{1}{\iota(X)^4}\int_{X} (-K_{X})^4$ denote the degree of $X$. $X$ is called prime if the Picard rank is one, it is equivalent to the equality $b_{2}(X)=1$. Let $W_d$ denote a del-Pezzo $4$-fold of degree $d$ with $\iota(W_d)=3$ and $V_d$ a Mukai $4$-fold of degree $d$ with $\iota(V_d)=2$.   While some of these varieties have moduli we use the shorthand notation $X =V_d$ to mean that $X$ is contained in this family.
 
The paper is concerned with the following question:
\begin{question} \label{ques}
Classify smooth, complex, prime Fano $4$-folds $X$ having a non-trivial $\mathbb{C}^*$-action.
\end{question} Let us mention some of the progress on Question \ref{ques}. If the action has $5$ fixed points, then $X =\mathbb{P}^4$ \cite{GS,JT}. If additionally the action extends to an effective action of a $2$-dimensional torus and has $6$ fixed points then $X = Q^4,W_5,V_{18}$ \cite{GLS}. If the action is semi-free action then $X = \mathbb{P}^4,Q^4,W_5,V_{14}$\cite{L3}. By \cite[Theorem 4.2]{L2} the intersection form of $X$ is positive definite, so if additionaly $\iota(X)>1 $ then by \cite[Lemma 6.2]{L3} and it follows that $X=\mathbb{P}^4,Q^4,W_5,V_{12},V_{14},V_{16},V_{18}$. Most of these results hold in the more general symplectic context, we have stated only the algebraic versions.

 To state the main result we use the notion of FP equivalence from \cite{L3}, complex projective manifolds with $\mathbb{C}^*$-actions are called FP-equivalent if there is an isomorphism between their fixed points set, respecting weights and the Chern classes of normal bundles.

\begin{mainthm}   \label{main}
Let $X$ be a smooth, complex, prime Fano $4$-fold, with an effective $\mathbb{C}^*$-action such that there is a component $F \subset X^{\mathbb{C}^*}$ with $\dim(F) \geq 2$. Then one of the following cases occurs:
\begin{itemize}
\item[a).] $X = \mathbb{P}^4$ the action is FP-equiv. to an action from Example \ref{linearexample}.
\item[b).] $X = Q^4$ the action is FP-equiv. to an action from \cite[Example 4.2]{L3} or  \cite[Example 4.11]{L3}.
\item[c).] $X= W_5$ the action is FP-equiv. to an action from \cite[Example 4.4]{L3}.
\item[d).] $X= V_{14}$ the action is FP-equiv. to an action from \cite[Example 4.12]{L3}.
\item[e).]  $\iota(X)=1$, $b_{4}(X)=14,$ $\int_{X} c_{1}^4 = 86$. $X^{\mathbb{C}^*} = \Pi_1,\Pi_2 \cup \{p_{1},\ldots,p_{6}, q_{1},\ldots, q_{6} \}$. Where $\Pi_{i}$ are planes and weights at $p_{i}$ are $\{-1,-1,1,2\}$ and the weights at $q_{i}$  $\{-1,-2,1,1\}$. For each $i=1,\ldots, 6$, $p_i $ and $q_i$ are contained in an invariant line  $L_{i}$ with generic stabilizer $\mathbb{Z}_2$, i.e. $X^{\mathbb{Z}_2} = \Pi_{1} \cup \Pi_{2} \cup L_{1} \cup \ldots \cup L_{6}$. 
\end{itemize}

\end{mainthm} The proof is given in Theorem \ref{mainbodymain}. The proof proceeds by studying the associated Hamiltonian $S^1$-action and also uses transcendental algebro-geometric techniques to analyze invariant divisors in $X$. In the first part of the paper the additional algebraic ingredient is primarily the weak Lefschetz theorem for smooth ample divisors.  These restrictions on divisors allow when $\iota(X) \leq 4$ i.e. $X \neq \mathbb{P}^4$, to deduce that the action is semi-free on a nighbourhood of $2$-dimensional fixed components. This implies that the value of the normalized Hamiltonian is $- 2$ which allows to restrict the weights at other components using similar arguments as were used in \cite[Section 3]{LP1} for components with $H = -1$. Some arguments involving the arithmetic of weights and localization theory are needed. 

The next step uses the fact that the closure of a $3$-dimensional cell in the Bialynicki-Birula decomposition, generates $H_{6}(X,\mathbb{R}) \cong \mathbb{R}$, therefore intersects every orbit closure, this is combined with the above restrictions to classify the actions to the desired cases. This seems to be relevant in more general situations, however note that not every action on a prime Fano $4$-fold $X$ has a $3$-dimensional cell; several appearing in Theorem \ref{main} don't. In the last section we reason that Theorem \ref{main} is a natural step to answering Question \ref{ques}.

\textbf{A.I. Statement.} I did not use A.I. tools for the mathematical work, nor for the writing process.
\section{Preliminaries}

The preliminaries which overlap with those of \cite{LP1,L3} have been somewhat abbreviated. The algebraic preliminaries not overlapping with those of \cite{LP1,L3} are given in detail in the relevant sections.

\textbf{Hamiltonian torus actions on Fano varieties.} Let $X$ be a smooth, complex, Fano $n$-fold with a non-trivial $\mathbb{C}^*$-action. The connection between $\mathbb{C}^*$-actions and Hamiltonian $S^1$-actions on Fano varieties and the normalization of the symplectic form and Hamiltonian by the weight sum formula have been explained in several papers e.g. \cite{GLS,L3}. Throughout we pass freely from a $\mathbb{C}^*$-action to the associated symplectic form with $c_{1}=[\omega]$ and to the Hamiltonian $S^1$-action with normalization $H=-\sum w_i$. For a fixed component $F$ we denote by $\lambda_{F}$ the number of negative weights along $F$. We the notation, $X_{\min},X_{\max}$ for the components of the components on which $H$ attains its $\min/\max$,  and $N_{\min},N_{\max}$ are the normal bundles of $X_{\min},X_{\max}$ in $X$. 

An isotropy submanifold $Y$ is a component of $X^{\mathbb{Z}_k}$ for $k >1$. The weight of $Y$ is the largest $k$ for which the inclusion holds. $Y$ is a $\mathbb{C}^*$-invariant complex submanifold of $X$, therefore a projective subvariety by Chow's theorem. For a fixed component $F \subset X^{\mathbb{C}^*}$, with $\dim(F)=m$ and non-zero weights $w_{1},\ldots, w_{n-m}$,  the dimension of the component of $X^{\mathbb{Z}_k}$ containing $F$ is $m + \# \{w_{i} \;| \; k \text{ divides } w_{i} \}$.

\textbf{Orbit closures and gradient spheres}.  We often consider orbit closures of non-trivial $\mathbb{C}^*$-orbits in $X$ and sometimes use the term gradient sphere to coincide with the symplectic terminology of \cite{LP1}. The closures of non-trivial orbits in the Zariski and analytic topology coincide, and are equal to the union of the orbit with two distinct fixed points. There are several direct proofs of this, to verify it quickly consider an equivariant embedding into projective space \cite{S}, where the orbit is given parametrically in standard form. Therefore, these are $\mathbb{C}^*$-invariant rational curves in $X$, possibly singular at the two fixed points, we interchange freely between the term orbit closure and gradient sphere.

For an orbit closure $S$  the weight $w(S)$ is the order of the stabilizer of a non-fixed point in $S$. If we denote the minimum $p =\min(S) $ and the maximum $q = \max(S)$, we will use the formula $w(S) \int_{S}c_1(X) = H(q)-H(p)$ \cite[Lemma 2.18]{LP1}. We often use this formula along with the following fact: If $w>0$(resp. $w<0$) is a weight at a fixed component $F \subset X^{\mathbb{C}^*}$, then there is an orbit closure $S$ with weight $|w|$ and minimum (resp. maximum) in $F$.

\textbf{Auxiliary localization results.} The localization of Betti numbers formula\cite{Ki} states that: $$b_{i}(X) = \sum_{F \subset X^{\mathbb{C}^*}} b_{i-2\lambda_{F}} (F). $$  Restricting to $\dim(X)=4$, we often use the ABBV localization formula for the class $1 \in H^{*}_{S^1}(X,\mathbb{Z})$, which integrates to $0$. In all cases where this formula is applied the action is semi-free on a neighbourhood of components of positive dimension, therefore the localization terms are given in \cite[Proposition 2.9]{L3}. For a $2$-dimensional component $F$ having weights $\pm \{1,1,0,0\}$ and normal bundle $N$ the expression is $c_{1}^2(N) - c_{2}(N)$. For a $1$-dimensional component $\Sigma$ with normal bundle $N = L_{1} \oplus L_2 \oplus L_{3}$ and associated weights $w_i\in \{-1,1\}$ for $i=1,2,3$, the term is $(-1)^{\lambda_{\Sigma}+1}  (\sum w_i c_{1}(L_{i}))$. The term associated to isolated fixed points with arbitrary weights are given by the standard formula: $\frac{1}{\prod w_i}.$

 We often implicitly simplify these formulas further for $2$-dimensional components via the results $b_{4}(X) = \sigma(X)$ \cite[Theorem 3.6]{L2}, and $\sigma(X) = \sigma(X^{\mathbb{Z}_{2}} \cap X^{\mathbb{Z}_{2}})$ \cite{JO}. In the right hand side of the latter equation  note that components of $X^{\mathbb{Z}_2}$ of dimension at least $2$ may contribute. In all cases where we apply ABBV; all components of $X^{\mathbb{Z}_{2}}$ of dimension at least two are extremal fixed components e.g. $X_{\min},X_{\max}$, and have dimension $2$. Therefore, the associated term of $\sigma(X^{\mathbb{Z}_{2}} \cap X^{\mathbb{Z}_{2}})$ is simply the self-intersection of these submanifolds i.e. $\int_{X_{\min}}c_{2}(N_{\min}), \int_{X_{\max}}c_{2}(N_{\max})$, summing to $b_{4}(X)$.

\textbf{Symplectic reduction and the Duistermaat-Heckman theorem.} For $c$ a regular value of $H$ the reduced space is the symplectic orbifold defined as $X_{c} = H^{-1}(c)/S^1$ with symplectic form $\omega_{c}$ define via the quotient map. For nearby reduced spaces the gradient flow of $H$ gives diffeomorphisms between the corresponding reduced spaces. The Duistermaat-Heckman theorem states that the corresponding path in $H^{2}(X_c,\mathbb{R})$ is linear with direction vector $e(H^{-1}(c))$. Defining $DH(c) = \int_{X_{c}} [\omega_c]^{n-1}$, then the volume of $X$ is given by $ \int_{X} \omega^{n} = n \int DH(x) dx$. The final result from \cite{GLS} which is used is that the jump of $DH$ when passing through an isolated fixed point with weights $w_i$ is: $\frac{1}{\prod w_i}.$

\section{A class of linear actions and actions fixing a divisor pointwise}
We begin this section by giving this example of linear torus actions on $\mathbb{P}^4$ which appear in the statement of Theorem \ref{main}.
\begin{example} \label{linearexample}
Let $a,b \in \mathbb{Z}$, be coprime with $b \neq 0$. Let $\mathbb{C}^*$ act on $\mathbb{P}^4$ by $$z.[z_0:z_1:z_2:z_3:z_4] = [z_0:z_1:z_2:z^a z_3: z^b z_4].$$ 
\end{example}
Note that  $\{z_3=z_4=0\} \subset (\mathbb{P}^4)^{\mathbb{C}^*}$, in particular there is a component $F \subset (\mathbb{P}^4)^{\mathbb{C}^*}$ such that $\dim(F) \geq 2$. The FP-equivelance classes are indexed by the reduced rational parameter $q = \frac{a}{b}$. For $q \neq -1,0,1$ the action has a hyperplane occurring as an isotropy submanifold. These are all the actions having a fixed component of dimension at least $2$, this can be proven by writing the action in standard form in homogeneous coordinates.

\begin{lemma} \label{projectiveaction} Let $\mathbb{C}^*$ act effectively on $\mathbb{P}^4$, assume that  $(\mathbb{P}^4)^{\mathbb{C}^*}$ contains a component of dimension at least $2$. Then the action is FP-equiv. to an action from Example \ref{linearexample}.
\end{lemma}

The following lemma about prime Fanos having a $\mathbb{C}^*$-action fixing a divisor pointwise will be needed.
\begin{lemma} \label{fixdiv} Let $X$ be a prime Fano $n$-fold with $n \leq 4$ with an effective $\mathbb{C}^*$-action having a fixed component $Y$ which is a divisor in $X$. Then $X=\mathbb{P}^n,Y=\mathbb{P}^{n-1}$.
\end{lemma}
\begin{proof}
Consider the corresponding Hamiltonian $S^1$-action, without loss of generality $Y= X_{\min}$ so by localization of Betti numbers, $X_{\max}$ is isolated. Note that by $n \leq 4$, that the only even Betti number that can vary is $b_{4}(X)$ when $n=4$, therefore the only non-extremal components are isolated with $\lambda=2$. By the Duistermaat-Heckman theorem, $X^{\mathbb{C}^*} = X_{\min} \cup X_{\max}$ (see the proof of \cite[Lemma 4.3]{L3}). Therefore by \cite[Corollary 6.5]{HH}, $X$ is equivariantly symplectomorphic to $\mathbb{P}^n$ with the Fubini-Study symplectic form. In particular,  $\iota(X) = n+1$ and therefore $X \cong \mathbb{P}^n$ by the Kobayashi-Ochiai theorem. 
\end{proof}

We note more generally that when $\dim(X) \leq 4$, extremal submanifolds are projective spaces.

\begin{lemma} \label{extremal}
Let $X$ be a prime Fano $4$-fold with an effective $\mathbb{C}^*$-action, then an extremal component $Y=X_{\min},X_{\max}$ is isomorphic to projective space.
\end{lemma}
\begin{proof}If $\dim(Y)=3$, this is Lemma \ref{fixdiv}. Note that $X$ and hence $Y$ is simply connected \cite{Li} and when $\dim(Y)>0$ then $b_{2}(Y)=1$ by localization of Betti numbers. For $\dim(Y) \leq 2$ these conditions characterize projective space. For surfaces, one may reason via Noether's formula for the holomorphic Euler characteristic and the fact that surfaces of general type satisfying equality in the Bogomolov-Miyaoka-Yau inequality are ball quotients.\end{proof}

The following corollary will be used at some points for notational convenience.

\begin{lemma} \label{extremalhomology}
Let $X$ be a prime Fano $4$-fold with an effective $\mathbb{C}^*$-action. Then $H_{2}(X,\mathbb{Z}) \cong \mathbb{Z}$.
\end{lemma}
\begin{proof} By Lemma \ref{extremal} the extremal submanifolds are projective spaces. By \cite[Proposition 5.2]{L3} the inclusion induces an isomorphism $H_{2}(F,\mathbb{Z}) \rightarrow H_{2}(X,\mathbb{Z})$. If one of the extremal fixed components is isolated then $X$ is rational \cite{BB}, so the torsion subgroup of $H_{2}(X,\mathbb{Z})$ vanishes. \end{proof}

Essentially the same proof works in dimension at most $6$, although this isn't needed. Smooth, complex, prime Fano $4$-folds with torsion in $H_{2}(X,\mathbb{Z})$ were constructed in \cite{OR}.

\section{Invariant divisors, Lefschetz theorems and the Fano index} \label{div}
In this section we use the weak Lefschetz theorem to derive some restrictions for torus actions on prime Fano varieties. For a smooth Fano variety $X$ let $Pic(X)$ denote the group of divisors on $X$ modulo linear equivelance. From the exponential sequence and Kodaira vanishing one obtains: $$Pic(X) \cong H^{2}(X,\mathbb{Z}).$$ 
Smooth Fano varieties are known to be simply connected, by the universal coefficients theorem the Picard group is torsion-free:
 $$Pic(X) \cong \mathbb{Z}^{b_{2}(X)}.$$ 
We will need the following well-known version of the weak Lefschetz theorem.
\begin{theorem} \label{wlt} \cite[Proposition 1.16]{So}
Let $X$ be a smooth $n$-dimensional projective variety and $Y \subset X$ a smooth ample divisor. Let $i: Y \rightarrow X$ denote the inclusion, then $i^{*} : H^{i}(X,\mathbb{Z}) \rightarrow  H^{i}(Y,\mathbb{Z})$ is an isomorphism for $i \leq n-2$.
\end{theorem}
\begin{proof} Let $m>0$ be an integer such that $m[Y]$ is very ample and let $r$ be the associated projective embedding. Note that, $r(X)$ has a hyperplane section whose underlying set is $Y$, therefore $X \setminus Y$ is isomorphic to an affine variety. Applying Poincar\'{e}-Lefschetz duality to $(X,Y)$ and the Andreotti-Frankel vanishing theorem to $X \setminus Y$ proves the result. \end{proof}
The following result is central to proof of Theorem \ref{main}, showing that smooth invariant divisors in prime Fano varieties of dimension at least $4$ with torus actions are very restrictive and in particular don't exist in Fano index $1$.

\begin{proposition} \label{invhpsu}
Let $X$ be a smooth, complex, prime Fano $4$-fold  admitting  a non-trivial $\mathbb{C}^*$-action.  Then if $X$ contains a smooth, $\mathbb{C}^*$-invariant divisor $Y$, then $Y$ is a prime Fano and $\iota(X) \geq \iota(Y) +1$. In particular, $\iota(X) \geq 2$.
\end{proposition}
\begin{proof} By the assumptions,  $Pic(X) \cong H^{2}(X,\mathbb{Z}) \cong \mathbb{Z}$. Let $a \in Pic(X)$ be a positive generator; that is the integral generator $a$ such that $a = k c_{1}(X)$, $k \in \mathbb{R}_{>0}$, note that $a$ is ample. Let $i: Y \rightarrow X$ denote the inclusion. Consider $[Y] = k a \in Pic(X)$ where $k \geq 1$. It follows that $[Y]$ is ample. By Theorem \ref{wlt}  $$i^{*}: H^{2}(X,\mathbb{Z}) \rightarrow H^2(Y,\mathbb{Z})$$ is an isomorphism, in particular $b_{2}(Y) = b_{2}(X) =1$. If $Y$ is fixed point wise, then by Lemma \ref{fixdiv}, $X \cong \mathbb{P}^4$, $Y \cong \mathbb{P}^{3}$. Otherwise, $Y$ itself has a non-trivial $\mathbb{C}^*$-action therefore is a prime Fano by Kleiman's criteria,  for instance since it is uniruled; orbit closures are rational curves in $Y$. In particular, $Pic(Y) \cong H^{2}(Y,\mathbb{Z}) \cong \mathbb{Z}$.

 Let $b$ be a positive generator of $H^{2}(Y,\mathbb{Z})$, so that $c_{1}(Y) = n_1b, \; n_1 = \iota(Y)>0$. Note that $c_{1}(N_{Y,X}) = n_2b$, where $n_2>0$ since $N_{Y,X}$ is the restriction of the ample line bundle associated to the class $ka \in Pic(X)$, therefore $N_{Y,X}$ is an ample line bundle on $Y$. Note that the isomorphism $i^{*}$ maps $a$ to $b$, therefore via the splitting $i^*TX = TY \oplus N_{Y,X}$, $\iota(X) = n_1 + n_2$, proving the result.\end{proof}

Proposition \ref{invhpsu}, aside from ruling out Fano index $1$ in some situations, gives the sharper inequality  $\iota(X) \geq \iota(Y) +1$, which is used in the following two lemmas to show that in index $\iota(X) \leq 4$  that the action is semi-free on a neighbourhood of all $2$-dimensional fixed components.

\begin{lemma} \label{minimumwghts}
Let $X$ be a smooth, complex, prime Fano $4$-fold with $\iota(X) \leq 4$ having a non-trivial $\mathbb{C}^*$-action and $S$ an extremal $2$-dimensional fixed component, assume for simplicity $S=X_{\min}$. Then the weights at $S$ are $\{1,1,0,0\}$. 
\end{lemma}
\begin{proof}
Suppose for a contradiction that $\iota(X) \leq 4$ and that there is a weight at $S$ having modulus greater than $1$. The associated isotropy component is an invariant, complex submanifold $Y \subset X$, with $\dim(Y)=3$. By Chow's theorem, $Y$ is a smooth invariant divisor in $X$. By Proposition \ref{invhpsu} $Y$ is a prime Fano variety. Note that $Y$ has a $\mathbb{C}^*$-action fixing a divisor pointwise, therefore by Lemma \ref{fixdiv}, $Y \cong \mathbb{P}^3$. By Proposition \ref{invhpsu}, $\iota(X) \geq \iota(Y)+1 =5$, the desired contradiction.\end{proof}

When the surface is non-extremal, from the same restriction a complete classification follows quickly from known results.

\begin{lemma} \label{nonext}
Let $X$ be a smooth, complex, prime Fano $4$-fold with $\iota(X) \leq 4$ with a non-trivial $\mathbb{C}^*$-action and $S$ an non-extremal $2$-dimensional fixed component. Then $X$ is FP-equivalent to the action on $Q^4$ described in \cite[Example 4.2]{L3}
\end{lemma}
\begin{proof}
Let $S$ be the $2$-dimensional fixed component, by localization and the Duitstermaat-Heckman theorem, $X_{\min}, X_{\max}$ are isolated and $X^{\mathbb{C}^*} = X_{\min} \cup X_{\max} \cup S$ (see the proof of \cite[Theorem 3.6]{L2}). Moreover, if  $S$ has a weight with modulus greater than $1$, then the associated isotropy component is an invariant, complex submanifold $Y \subset X$, with $\dim(Y)=3$.. By Chow's theorem, $Y$ is a smooth invariant divisor in $X$ and by Proposition \ref{invhpsu} $\iota(X) \geq \iota(Y) + 1$. By Lemma \ref{fixdiv} $Y \cong \mathbb{P}^3$ so $\iota(X) \geq 5$, a contradiction. Therefore the weights at $S$ are $\{-1,1,0,0\}$. Moreover, considering sphere with maximum on $S$, it intersects the closure of the upward flowing cell of $S$ transversely in a point so it generates $H_{2}$. Moroever the area of $S$ is equal to $|H_{\max}| \geq 4$, therefore since $\iota(X) \leq 4$ the weights at $X_{\min}$ are $\{1,1,1,1\}$, similarly the weights at $X_{\max}$ are $\{-1,-1,-1,-1\}$. Therefore the action is semi-free and the result follows from \cite[Proposition 4.3]{L3}.
\end{proof}

\section{Extremal components of dimension $2$: Maximal downward chains}

It remains to deal with extremal $2$-dimensional fixed components, by Lemma \ref{minimumwghts} the action is semi-free on a neighbourhood of them, by reversing the torus action we can without loss of generality assume that $X_{\min}$ is $2$-dimensional. The key object used to classify the actions is that of maximal downward chains, introduced and studied in \cite[Section 3]{LP1}. A downward chain is a collection of gradient spheres $s_{1},\ldots, s_{k}$, with $w(s_i) >1$ and such that $\min(s_i) = \max(s_{i+1})$, the chain is called maximal if all the negative weights at $\min(s_{k})$ are equal to $-1$. To study maximal downward chains we are naturally led to study fixed components with all weights equal to $-1$. The first case we deal with is isolated fixed points with index $2$.

\begin{lemma} \label{lowisolated}
Let $X$ be a smooth, complex, prime Fano $4$-fold with with $\iota(X) \leq 4$ with a non-trivial $\mathbb{C}^*$-action and $\dim(X_{\min}) = 2$. Then if $p$ is an isolated fixed point with $\lambda_p=2$ and all of the negative weights along $p$ are $-1$, then the weights are $p$ are either $\{-1,-1,1,2\}$ or $\{-1,-1,1,1\}$. 
\end{lemma}
\begin{proof}

By Lemma \ref{minimumwghts} the weights at $X_{\min}$ are $\{1,1,0,0\}$. Letting the weights at $p$ be $\{-1,-1,a,b\}$ with $a,b>0$. It holds that, $H(p) =  2-a-b > H(X_{\min}) = -2$, the result follows.
\end{proof}

In the above situation, the above lemma gives a strong restriction on maximal downward chains consiting of index $2$ isolated fixed points, showing the length is at most $1$. Later we will see that by the condition $b_{2}(X)=1$, this restriction essentially classifies all maximal chains.

In this proof, in some points we will briefly use the notion of isotropy sphere, that is an orbit closure that is a component of $X^{\mathbb{Z}_{k}}$ for some $k$, hence smooth. Note that an isotropy exists at an isolated fixed point whenever there is a weight $w$ with $|w|>1$ coprime to all the other weights. The only additional property we will need about isotropy spheres which doesn't hold in general for gradient spheres is the following. If $w$ is the weight of isotropy sphere $S$, then $w$ (resp. $-w$) is a weight at $\min(S)$ (resp. $\max(S)$).

\begin{lemma} \label{isolemmaone}
Let $X$ be a smooth, complex, prime Fano $4$-fold with with $\iota(X) \leq 4$ with a non-trivial $\mathbb{C}^*$-action and $\dim(X_{\min}) = 2$. If $p$ is an isolated fixed point with weights $\{-1,-1,1,2\}$, then if the maximum of the gradient sphere with weight $2$ with minimum $p$, say $q$ satisfies $\lambda_q=2$, then the weights at $q$ are $\{-2,-1,1,1\}$. 
\end{lemma}
\begin{proof}
By Lemma \ref{minimumwghts} the weights at $X_{\min}$ are $\{1,1,0,0\}$ and $H(X_{\min})=-2$. Note that by the form of the weights at $p$ the gradient sphere with weight $2$ containing $p$ and $q$ is in fact an isotropy sphere. Therefore, the weights at $q$ are $\{-2,a,b,c\}$ where $a<0$, $b,c>0$. By \cite[Lemma 2.6]{T}, $a,b,c$ are odd. Assume for a contradiction that $b+c > 2$, so that by the above oddness, it holds moreover that $b+c > 3$. Then $H(q) = 2-a -b -c  < -a -1,$ and  if $|a|>1$ there is a gradient sphere with weight $a$ with maximum $q$, denote it's minimum by $q'$. Then $H(q') < H(q) + a  < -1$, a contradiction since every gradient sphere intersecting $X_{\min}$ has weight $1$.  If $a=-1$, $H(q)=3- b- c \geq 1$, since $q$ is the maximum of a sphere with weight $2$ and minimum $p$ and $H(p)=-1$, therefore  $b,c=1$, a contradiction.

Therefore, the weights at $q$ are $\{-2,a,1,1\}$,  where $a<0$ is odd and $H(q) = -a$. If $a<-1$, so that by the oddness $a \leq -3$, there is an isotropy sphere with minimum $p'$ with $H(p') \leq 0$ and  $-a \geq 3$ is a weight at $p'$. Note that all of the negative weights at $p'$ are $-1$, so this contradicts Lemma \ref{lowisolated}, since the only odd positive weight which is possible is $1$. Therefore $a=1$, proving the lemma.
\end{proof}

The following shows that a downward maximal chain always stops at a fixed component of positive dimension.

\begin{lemma} \label{maxwghts}
Let $X$ be a smooth, complex, prime Fano $4$-fold with $\iota(X)\leq 4$ with a non-trivial $\mathbb{C}^*$-action and $\dim(X_{\min}) = 2$. Suppose that $F$ is fixed componnent of positive dimension, not equal to $X_{\min}$, then all of the negative weights are $F$ are $-1$.
\end{lemma}
\begin{proof}
By Lemma \ref{minimumwghts} the weights at $X_{\min}$ are $\{1,1,0,0\}$ and $H(X_{\min})=-2$. Note that the assumptions and localization of Betti numbers imply every non-extremal component not equal to $F$ is isolated and has index $2$. If there is a weight $w<-1$, then consider the maximum downward chain containing $F$, since the weights at $X_{\min}$ are $\{1,1,0,0\}$, the minimum of the final sphere is an isolated fixed point of index $2$. By  Lemma \ref{lowisolated} the weights of this point are $\{-1,-1,1,2\}$ and by Lemma \ref{isolemmaone} the weights at the maximum of the final gradient sphere are $\{-1,-2,1,1\}$, a contradiction.
\end{proof}

As above, a natural first step for studying maximal downward chains is to study fixed components with all negative weights equal to $-1$, we now carry this out for fixed curves.

\begin{lemma} \label{isolemmatwo}
Let $X$ be a smooth, complex, prime Fano $4$-fold with $\iota(X)\leq 4$ with a non-trivial $\mathbb{C}^*$-action and $\dim(X_{\min}) = 2$. Then if $\Sigma$ is a $1$-dimensional component, then the weights along $\Sigma$ are $\{-1,-1,-1,0\}$, or  $\{-1,-1,k,0\}$ where $1 \leq k \leq 3$.
\end{lemma}
\begin{proof}

By Lemma \ref{minimumwghts} the weights at $X_{\min}$ are $\{1,1,0,0\}$ and $H(X_{\min})=-2$. By Lemma \ref{maxwghts} all the all the negative weights along $\Sigma$ are $-1$. Note that $b_{2i}(X_{\min}) = 1$ for $i=0,1,2$ and therefore for a fixed surface $\Sigma$ by localization and $b_{2i}(\Sigma)=1$ for $i=0,1$,  $\Sigma$ must satisfy $\lambda_{\Sigma} =2,3$. If $\lambda_{\Sigma}=3$, the claim follows.  If $\lambda_{\Sigma}=2$ then the weights are $\{-1,-1,k,0\}$ where $k>0$. Then $H(\Sigma) = 2-k \geq -1$, giving $k \leq 3$.
\end{proof}

So far we have the restrictions on the weights at fixed components of positive dimension and isolated fixed points of index $2$ coming from analysis of gradient spheres. It remains to derive similar restrictions for isolated fixed point with index $3,4$. In this case the restrictions coming from downward flowing chains are more partial and are strengthened in the next section using the Bialynicki-Birula decomposition. Note that the existence of an isolated fixed point with $\lambda=3$ along with $b_2(X)=1$ and localization of Betti numbers implies $X_{\max}$ is isolated, we often denote it $p_{\max}$. 

\begin{lemma} \label{isohighindex}
Let $X$ be a smooth, complex, prime Fano $4$-fold with $\iota(X)\leq 4$ with a non-trivial $\mathbb{C}^*$-action and $\dim(X_{\min}) = 2$. Suppose that  there is an isolated fixed point $p$ such that $\lambda_{p} =3$ and let $p_{\max}$ be the maximum fixed point. Then the following hold:
\begin{itemize}
\item[a).] The negative weights at $p$ are either $-1,-2$.
\item[b).] $p$ and $p_{\max}$ are not contained in an isotropy submanifold of dimension at least $2$. In particular, the negative weights at $p$ are either $\{-1,-1-1\}$ or $\{-1,-1-2\}$. 
\item[c).] Suppose there is a gradient sphere containing $p_{0}$ and $p_{\max}$. Let $w$ be the positive weight at $p_0$. Then the weights at $p_{max},p_0$ are $\{a,b,c,-w\}$, $\{a',b',c',w\}$ respectively,  where $\{a,b,c\}$ and $\{a',b',c'\}$ are equal to either $ \{-1,-1,-1\} $ or $ \{-1,-1,-2\}.$

\item[d).] Suppose that there is a fixed curve $\Sigma$ with weights $\{-1,-1,1,0\}$, then the weights at $p_{\max}$ are $\{-1,-1,-1,-1\}$ or $\{-1,-1,-1,-2\}$.
\end{itemize}
\begin{proof}
By Lemma \ref{minimumwghts} the weights at $X_{\min}$ are $\{1,1,0,0\}$ and $H(X_{\min})=-2$. Note that by the assumptions for every isolated fixed point $q$ with $H(q)<H(p)$ satisfies $\lambda_{q}=2$, and the only non-isolated fixed component is $X_{\min}$. The claims are all proved by a combination of Lemma \ref{lowisolated}  and Lemma \ref{isolemmaone}, we give more details. 

\textit{Proof of  a).}The if there is a weight at $p$ with $w<-1$ then consider the maximal downward chain, by Lemma \ref{lowisolated} the weights at the minimum of the final sphere are $\{-1,-1,1,2\}$, and by Lemma \ref{isolemmaone} the chain has one gradient sphere, therefore $w= -2$, proving a).

\textit{Proof of  b).} Let $N$ be a component of $X^{\mathbb{Z}_k}$, with $\dim(N) \geq 2$ and containing $p$ or $p_{\max}$, then note that the minimum of $N$, $p_{N}$ is not $X_{\min}$ and has at least two positive weights so it is isolated with $\lambda_{p_{N}}=2$. By Lemma \ref{isolemmaone} the negative weights at $p_{N}$ cannot be equal to $-1,-1$. Then considering a maximal downward containing $p_{N}$ by Lemma \ref{isolemmaone} gives the the minimum of the final sphere are $\{-1,-1,1,2\}$, and by Lemma \ref{isolemmaone} the chain has one gradient sphere, and the weights at $p_{N}$ are $\{-1,-1,1,2\}$ contradicting the fact that $p_{N}$ is containined in $N$.

\textit{Proof of  c).} Let $w$ be the weight of the gradient sphere containing $p$ and $p_{\max}$. Note that this is the only gradient sphere between these fixed point because precisely one of the weights at $p$ is positive. Therefore if $w'<-1$ is a weight not equal to $-w$, then the chain cannot intersect  minimum of every sphere in the corresponding maximal chain is isolated with $\lambda=2$ and therefore by  Lemma \ref{isolemmaone} gives that the weights at the minimum of the final sphere are $\{-1,-1,1,2\}$, and by Lemma \ref{isolemmaone} the chain has one gradient sphere, therefore $w'=-2$. This proves the statement if $w \neq 2$, if $w=2$, then note that by b). three out of the four weights at   $p$ and $p_{\max}$ are odd therefore the same argument gives the desired claim.

\textit{Proof of  d).} As above, assuming a weight $w<-1$ at $p_{\max}$ and considering a maximal downward chain, it cannot intersect $\Sigma$, therefore every fixed component after $p_{\max}$  is isolated with index $2$, therefore the claim follows as above.
\end{proof}
\end{lemma}

The following final lemma will be useful and just uses the fact that the integral of $c_{1}(X)$ on each sphere is a multiple of $\iota(X)$. Therefore $H(S_{\max}) - H(S_{\min}) = w\int_{S} c_{1}(X)$ \cite[Lemma 2.18]{LP1} is also divisible by  $\iota(X)$. Here we define a free downward chain as a sequene of gradient spheres with $\min(S_{i}) = \max(S_{i+1})$, the difference to downward chains is that we allow gradient spheres with weight $1$. it is not hard to see that we can find a free downward chain of sphere connecting any fixed point to $X_{\min}$.

\begin{lemma} \label{modulo}
Let $X$ be a smooth, complex, prime Fano $4$-fold with $\iota(X)\leq 4$ with a non-trivial $\mathbb{C}^*$-action and $\dim(X_{\min}) = 2$. Then for each fixed component $F \subset X^{\mathbb{C}^*}$, $H(F) = -2 \mod \iota(X)$.
\end{lemma}
\begin{proof}
Consider a free downward chain of gradient spheres going down from $F$, then eventually it reaches $X_{\min}$. By \cite[Lemma 2.18]{LP1} $H(\max(S_i)) - H(\min(S_i))$ is divisible by $\iota(X)$ for all $i$, the result follows.
\end{proof}
\section{Analysis of $3$-dimensional cells}

We now proceed to complete the classification when there is an extremal fixed component of dimension $2$, further analysing maximal downward chains and using an additional restriction from the Bialynicki-Biirula decomposition. When the Bialynicki-Birula cell of a fixed submanifold is $3$-dimensional,  then the Poincar\'{e} dual of it's closure generates $H_{6}(X,\mathbb{R}) \cong \mathbb{R}$ rationally and therefore it intersects every gradient sphere in $X$. This is strongly restrictive because gradient spheres are abundant, in particular they cover $X$.

 For a fixed component $F \subset X^{\mathbb{C}^*}$ denote by $C^{\pm}(F)$ the BB-cell with sink/source $F$, it is a locally closed subvariety isomorphic to a linear $\mathbb{C}^{m}$-bundle over $F$ where $m = n - \dim(F) - \lambda_{F}/m=\lambda_{F}$ .

For the proof of the Lemma \ref{dcell}, we only need two properties of closures Bialynicki-Birula of $\mathbb{C}^*$-actions on smooth complex Fano varieties, which we state in the form of a lemma. 
\begin{lemma} \label{bbcelllemma}Let $X$ be a smooth, complex, Fano variety with a $\mathbb{C}^*$-action and $F \subset X^{\mathbb{C}^*}$. Then the following hold: \begin{enumerate}
\item[a).] The closure of the cell $C^{-}(F)$ is a closed subvariety with $\dim(\overline{C^{-}(F)}) = \dim(C^{-}(F))$.
\item[b).] The underlying set of $\overline{C^{-}(F)} $ is the union of orbit closures of orbits contained in $C^{-}(F)$. In particular,
$$ \overline{C^{-}(F)} \setminus F \subset H^{-1}(-\infty, H(F)).$$
\end{enumerate}
\end{lemma}
\begin{proof}
Note first that $ C^{-}(F) \setminus F \subset H^{-1}(-\infty, H(F)),$ therefore it is sufficient to show that  $\overline{C^{-}(F)} \setminus C^{-}(F) \subset H^{-1}(-\infty, F)$.

As in \cite[Theorem 3]{BB1} the proof proceeds by considering an equivariant embedding into projective space $\varphi: X \rightarrow \mathbb{P}^{N}$ \cite{So}. To keep the distinction clear, we use $C$ for BB-cells of $X$ and $\mathcal{C}$ for BB-cells in $\mathbb{P}^{N}$. The action on $\mathbb{P}^{N}$ may be written as

$$z.[z_0:z_1:\ldots z_N] = [z_0:z^{w_{1}} z_1: \ldots z^{w_{N}} z_N] ,$$ where $w_{i}$ are non-negative integers such that $w_{i} \leq w_{i+1}$ for $i \leq N-1$. The Hamiltonian $H_{p}$ takes the form:$$H_{P}([z_0:z_1:\ldots z_N]) = \frac{c \sum w_i|z_i|^2}{\sum |z_i|^2},$$ where $c>0$ is a constant depending on how the symplectic form is normalized.  Let $H$ be the Hamiltonian of $X$ and $H_{P}$ the Hamiltonian on $\mathbb{P}^{N}$. Since $\varphi$ is an equivariant embedding, $H = H_{P} \circ \varphi$ after subtracting a suitable constant. A fixed component of $\mathbb{P}^{N}$ takes the form 
$$F = \{z_{0} = \ldots = z_{k-1} = z_{k+r +1 } = \ldots = z_{N}=0\},$$ with $F \cong \mathbb{P}^{r}$. Then note that: $$\mathcal{C}^{-}(F) = \{  z_{k+r +1 } = \ldots = z_{N}=0\}  \setminus  \{  z_{k } = \ldots = z_{k+r}=0\}, $$ that is $\mathcal{C}^{-}(F) \cong \mathbb{P}^{k+r-1} \setminus \mathbb{P}^{k-1}$. To see this, consider orbits in parametric form and multiply all homogeneous coordinates by the variable $z^{-w_{k}}$ then taking $z \rightarrow \infty$. The Zariski closure satisfies: $$\overline{\mathcal{C}^{-}(F)} = \{  z_{k+r +1 } = \ldots = z_{N}=0\} \cong \mathbb{P}^{k+r-1} . $$  Note that $\overline{\mathcal{C}^{-}(F)} \setminus  \mathcal{C}^{-}(F) \subset H_{P}^{-1}(-\infty, F')$.

Next note that each component of $X$, say $F'$ satisfies $\varphi(F') \subset F$ for some fixed component $F \subset (\mathbb{P}^n)^{\mathbb{C}^*}$, otherwise  $\varphi(F')$ intersects a non-trivial orbit. Moreover, since $\varphi$ is an equivariant embedding considering limits in orbits gives $\varphi(C^{-}(F')) \subset \varphi(X) \cap \mathcal{C}^{-}(F)$. Therefore, \begin{equation} \label{closureequationone}\overline{\varphi(C^{-}(F'))}  \subset  \varphi(X) \cap \overline{\mathcal{C}^{-}(F)} ,\end{equation} 
by the inclusion $\overline{A \cap B} \subset \overline{A} \cap \overline{B}$ holding in an arbitrary topological space. Moreover, since $\varphi$ is an embedding,  $\varphi(\overline{C^{-}(F')}) =  \overline{\varphi(C^{-}(F'))}^{\varphi(X)},$ where the right hand side closure is taken in $\varphi(X)$. Since $\varphi(X)$ is closed in the Zariski topology the closure in $\varphi(X)$ is the intersection of the closure in $X$ with $\varphi(X)$ i.e. \begin{equation}\label{closureequationtwo} \varphi(\overline{C^{-}(F')}) = \overline{\varphi(C^{-}(F'))}^{\varphi(X)} = \overline{\varphi(C^{-}(F'))}  \cap  \varphi(X) =  \overline{\varphi(C^{-}(F'))} .  \end{equation}

Now we are ready to conclude. By Equation (\ref{closureequationone}) $ \overline{\varphi(C^{-}(F'))} \setminus \varphi(C^{-}(F'))  \subset   \overline{\mathcal{C}^{-}(F)} \setminus  \mathcal{C}^{-}(F) \subset H_{P}^{-1}(-\infty, F')$. Equation (\ref{closureequationtwo}) permits us to pull back via $\varphi$, giving $\overline{C^{-}(F)} \setminus C^{-}(F) \subset H^{-1}(-\infty, F)$, which is the required statement.  
 \end{proof}

 In the following lemma we make precise the restriction imposed by $3$-dimensional cells when they do exist.
 
\begin{lemma} \label{dcell}
Let $X$ be a smooth, complex, prime Fano $4$-fold with a non-trivial $\mathbb{C}^*$-action and $\dim(X_{\min}) = 2$. If $\Sigma$ is a $1$-dimensional component with $\lambda_{\Sigma} = 2$, then $H^{-1}([H(\Sigma), \infty)) \cap X^{\mathbb{C}^*} = \Sigma \cup X_{\max}$. Similarly, if $p$ is an isolated point with $\lambda_{p} = 3$, then $H^{-1}([H(p), \infty)) \cap X^{\mathbb{C}^*} = \{p\} \cup X_{\max}$. In both cases $X_{\max} = p_{\max}$ is an isolated fixed point.
\end{lemma}
\begin{proof}  Consider the divisor $D = \overline{C^{-}(\Sigma)} \subset X$ of dimension $3$. By the fact that $X$ is prime $D$ intersects every curve in $X$. By Lemma \ref{bbcelllemma} $D \subset H^{-1}((-\infty, H(\Sigma)])$ and $D \cap H^{-1}(H(\Sigma)) = \Sigma$. Supposing for a contradiction the existence of a fixed point $q$ in $H^{-1}([H(\Sigma), \infty)) \cap X^{\mathbb{C}^*} $ not contained in  $ \Sigma \cup X_{\max}$ then a gradient sphere with minimum on $q$ cannot intersect $D$ by the above properties. Therefore $D$ is disjoint from the gradient sphere with minimum on $q$, a contradiction.  Under the assumption of the second statement, we let $D = \overline{C^{-}(p)}$, and use the same argument. The last claim follows from localization of Betti numbers.
\end{proof}

The lemma has the following immediate consequence. 

\begin{lemma} \label{indextwoweights}
Let $X$ be a smooth, complex, prime Fano $4$-fold with $\iota(X)\leq 4$ with a non-trivial $\mathbb{C}^*$-action and $\dim(X_{\min}) = 2$.  Then for an an isolated fixed point $p$ with $\lambda_{p} = 2$, the weights are either $\{-1,-1,1,1\}$,  $\{-1,-2,1,1\}$ or $\{-1,-1,1,2\}$,
\end{lemma}
\begin{proof}
If all the negative weights at $p$ are $-1$ then this is Lemma \ref{lowisolated}. If there is a negative weight $w<-1$ then consider a maximal downward chain containing $p$. Note that by the assumptions every non-extremal component is either isolated with $\lambda=2,3$ or a curve with $\lambda=2$. By Lemma \ref{dcell} an isolated fixed point with $\lambda =3 $ or a curve wiith  $\lambda=2$ cannot appear as a minimum of spheres in the chain. Therefore, all the fixed points of spheres in the chain are isolated with  $\lambda=2$. Therefore by  Lemma \ref{lowisolated} the weights at the minimum of the last sphere are $\{-1,-1,2,1\}$  and by Lemma \ref{isolemmaone} the chain has length one and the maximum of the first sphere has weights  $\{-1,-2,1,1\}$, proving the lemma.
\end{proof}

Lemma \ref{lowisolated} also allows us to prove further restrictions on the weights at index $3$ and $4$ isolated fixed points.

\begin{lemma} \label{Isolatedweightslemma}
Let  $X$  be a smooth, complex, prime Fano $4$-fold with $\iota(X) \leq 4$ with a non-trivial $\mathbb{C}^*$-action and $\dim(X_{\min}) = 2$,  such that every other fixed component other than $X_{\min}$ is isolated. Let $p_{0}$ be the isolated fixed point with $\lambda_{p_0} = 3$. Let $w$ be the positive weight at $p_0$, then the weights at $p_{max},p_0$ are $\{a,b,c,-w\}$, $\{w,a',b',c'\}$,  where $\{a,b,c\}$ and $\{a',b',c'\}$ are equal to $ \{-1,-1,-1\} $ or $ \{-1,-1,-2\}.$
\end{lemma}
\begin{proof}
By Lemma \ref{dcell} the gradient sphere with minimum $p_0$ has maximum $p_{\max}$, therefore the statement follows from Lemma \ref{isohighindex} c).\end{proof}

\section{Completing the classification}

We are now almost ready to complete the proof of Theorem \ref{main}, the last lemma which is needed only in the most difficult case of $\iota(X)=1$, allows one to analyse the Duistermaat-Heckman function on a neighbourhood of the extremal $2$-dimensional component $X_{\min}$. Note that by Lemma \ref{lowisolated} all fixed components on level $H=-1$ have weights $\{-1,-1,1,2\}$ whenever $\iota(X) \leq 4$.

\begin{lemma} \label{DHgen}
Let $X$ be a smooth, complex, prime Fano $4$-fold with $\iota(X) =1$ with a non-trivial $\mathbb{C}^*$-action and $\dim(X_{\min}) = 2$, such that on level $H=-1$, every fixed component has weights $\{1,2,-1,-1\}$.  Let $k = \int_{X_{\min}} c_2(N_{\min})$ and $m$ be the number of fixed points with weights $\{1,2,-1,-1\}$. Then the Duistermaat-Heckman function on levels $(-2,0)$ satisfies: 
\begin{equation}3!DH(-2+x) = 
\begin{cases}
3x + 6x^2 + x^3(4-k), \;\; x \in (0,1)\\
3x + 6x^2 + x^3(4-k) + \frac{m(x-1)^2}{2},  \;\; x \in (1,2).
\end{cases}
\end{equation}
\end{lemma}
\begin{proof}
By Lemma \ref{extremal} have that $X_{\min} = \mathbb{P}^2$ and since $\iota(X)=1$, $c_{1}(N_{\min}) = -2h$ \cite[Proposition 5.2]{L3} and $c_{2}(N_{\min}) = kh^2$. By Lemma \ref{minimumwghts} the weights at $X_{\min}$ are $\{1,1,0,0\}$. We have that for $c \in (0,1)$, $X_{-2+c} \cong \mathbb{P}(N_{\min})$, we recall that $H^{*}(X_{c},\mathbb{Z}) \cong \mathbb{Z}[\eta,\xi]/(\eta^3, \xi^2 -2\eta \xi + k \eta^2)$. The top degree products are $\xi^3 = 4-k, \eta^3=0, \eta^2 \xi =1, \eta \xi^2  = 2$. 

It holds that, $[\omega_{-2+x}] = \eta + x\xi$ for $x \in (0,1)$. Moreover, $(\eta + x \xi)^2 = \eta^2 + 2x \eta \xi + x^2 \xi^2$.
$$[\omega_{-2+x}]^3 = (\eta + x \xi)( \eta^2 + 2x \eta \xi + x^2 \xi^2) = 3x+6x^2+x^3(4-k),$$
this gives the required formula for $x \in (0,1)$. The jump of $DH$ assosiated to each fixed point with weights $\{-1,-1,1,2\}$ is $\frac{1}{2}$, giving the desired formula for $x \in (1,2)$.
\end{proof}

We are now ready to move towards proving Theorem \ref{main}. The proof is divided into cases depending on $\dim(X_{\max}) =0,1,2$. The case $\dim(X_{\max}) =0$, splits into two cases depending on whether there is a fixed curve or not. We order the cases in reverse order of difficulty. In the following lemma we complete the proof in the case that  $\dim(X_{\max}) =0$ and there is no fixed curve, this ammounts to assuming that $X_{\min}$ is the only component of positive dimension.

In the proof we define certain multisets for notational convenience. A multiset $M$ is a set where repetition of elements is allowed. It is the appropriate notion for dealing with arithmetic of weights because weights have no natural order and can have repetitions, in particular it avoids statements involving lists of elements.  Denote by $|M|$ the underlying set of $M$ and $S(M)$ the sum of elements in $M$. 

\begin{lemma} \label{maxcurve}
There does not exist, $X$ a smooth, complex, prime Fano $4$-fold with $\iota(X) \leq 4$ with a non-trivial $\mathbb{C}^*$-action and $\dim(X_{\min}) = 2$,  such that every other fixed component other than $X_{\min}$ is isolated.
\end{lemma}
\begin{proof}

 By Lemma \ref{extremal} have that $X_{\min} = \mathbb{P}^2$. By Lemma \ref{extremalhomology} $H_{2}(X,\mathbb{Z}) \cong \mathbb{Z}$, in particular $i_{*}: H_{2}(X_{\min},\mathbb{Z}) \rightarrow H_{2}(X,\mathbb{Z})$ is an isomorphism. By Lemma \ref{minimumwghts} the weights at $X_{\min}$ are $\{1,1,0,0\}$. From Lemma \ref{indextwoweights} the weights at all fixed points with index $2$ are either $\{-1,-1,1,1\}$, $\{-1,-1,1,2\}$ or $\{-1,-2,1,1\}$.

Next, we classify the possibilites for the weights at the fixed points with $\lambda=3,4$. Let $p_0,p_{\max}$ denote the fixed points with index $3,4$ respectively, and $w>0$ the positive weight at $p_0$. 
By Lemma \ref{dcell} the gradient sphere $S$ with minimum $p_0$ has maximum $p_{\max}$, therefore by Lemma \ref{isohighindex} c). the weights at $p_{\max},p_0$ are $\{a,b,c,-w\}$ and $\{a',b',c',w\}$, and defining multisets $F = \{a,b,c\}$, $F'=\{a',b',c'\}$, it holds that $F,F' = \{-1,-1,-1\}, \{-1,-1,-2\}$. In particular, $|S(F') - S(F)| \leq 1$. Since $S$ intersects $\overline{C^{-}(p_0)}$ transversely at one point, $[S]$ generates $H_{2}(X,\mathbb{Z}) \cong \mathbb{Z}$ integrally, therefore \begin{equation} \label{integral} \int_{S} c_{1}(X) = 2 + \frac{S(F') -S(F)}{w} = \iota(X). \end{equation}
This equation is used in the remainder of the argument, which splits depending on whether $w>1$ or $w=1$. 

$\mathbf{w>1}$. Firstly assume $w>1$, then by the inequality $|S(F') - S(F)| \leq 1$ and Equation (\ref{integral}), $F = F'$, and $\iota(X)=2$.  Either $F = \{-1,-1,-1\}$ or $ F = \{-1,-1,-2\}$. If $F =\{-1,-1,-1\}$, then since $\iota(X)=2$, $H(p_0) = 3-w \geq 0$ so $w=2,3.$ If $w=2$ the weights are $p_{0}$ are $\{-1,-1,-1,2\}$, so $H(p_0)=1$, contradicting Lemma \ref{modulo} and  $\iota(X)=2$.
If $w=3$ the weights are $p_{\max},p_{0}$ $\{-1,-1,-1,-3\}$, $\{-1,-1,-1,3\}$. Note that $X^{\mathbb{C}^*}$ has three fixed components, by Lemma \ref{dcell}, therefore $b_{4}(X)=1$. To see this, note that a fixed point with weights $\{-1,-1,1,1\}$ is ruled out directly and a pair of fixed points with weights $\{-1,-1,1,2\}$, $\{-1,-2,1,1\}$ is ruled out because the fixed point $q$ with weights $\{-1,-2,1,1\}$ satisfies $H(q)=1$, contradicting   Lemma \ref{dcell}. By \cite[Theorem 3.6]{L2} and \cite[Lemma 6.2]{L3} $X$ is a Mukai $4$-fold of genus $g=7,8,9,10$ none of which satisfy that condition $b_{4}(X)=1$. If  $F = \{-1,-1,-2\}$ then $H(p_0) = 4 -w $ is even by Lemma \ref{modulo}, therefore $w$ is even, but this contradicts Lemma \ref{isohighindex} b).

$\mathbf{w=1}$. Therefore we may assume that $w=1$,  this case naturally splits into $\iota(X)>1$ and $\iota(X)=1$.

$\mathbf{w=1, \;\iota(X) > 1.}$  Suppose first  $\iota(X)>1$ Equation (\ref{integral}) becomes $S(F') - S(F)   = \iota(X)-2.$ Since $S(F') - S(F) \leq 1$, $\iota(X)=2,3$. First suppose $\iota(X)=2$ so that $S(F') = S(F)$, and so $F=F' = \{ -1,-1,-1\} $ or $F = F' = \{-1,-1,-2\}$.  In the first case, then note that there cannot be fixed points with weights $\{-1,-1,1,2\}$ and  $\{1,1,-1,-2\}$ by Lemma \ref{modulo}. Therefore the action is semi-free and ruled out by \cite[Theorem A]{L3}. In the second case, $H(p_{\max})= 5,$ which contradicts $\iota(X)=2$ by  Lemma \ref{modulo}. If $\iota(X)=3$ $F = \{ -1,-1,-2\} $ and $F' = \{-1,-1,-1\}$ therefore $H(p_{\max}) = 5$,  contradicting $\iota(X)=3$ by  Lemma \ref{modulo}.

$\mathbf{w=\iota(X) = 1.}$ Therefore suppose finally that $\iota(X)=1$ and $w=1$. Equation (\ref{integral}) becomes  $S(F') - S(F)  = -1.$  Therefore, since $F,F' = \{-1,-1,-1\}, \{-1,-1,-2\}$ the only possibilities for the weights are  $ \{-1,-1,-1,-1\}$ and  $ \{1,-1,-1,-2\}$ at $p_{\max},p_{0}$ respectively.

 Let $N_0$ denote the number of points with weights $\{-1,-1,1,1\}$ and $N_{1}$ the number of points with index $2$ such that the moduli of the weights are $\{1,1,1,2\}$ i.e. the total number of points with index $2$ where the weights are either $\{-1,-1,1,2\}$, or $\{-1,-2,1,1\}$. Since $p_0$ has weights $\{-1,-1,-2,1\}$, considering the minimum of the corresponding isotropy sphere with weights $2$, gives the the number of fixed points with weights $\{-1,-1,1,2\}$ is one more than the number with weights $\{-1,-2,1,1\}$. In particular, $N_1$ is odd.

By applying ABBV for the class $1$:  $$c_{1}(N_{\min})^2 - c_{2}(N_{\min}) + N_0 + \frac{N_{1}}{2} + \frac{1}{2} =0,$$ see the preliminaries for the localization terms. Moreover, by localization of Betti numbers $b_{4}(X) = 1 + N_0 + N_1$. Since $\iota(X)=1$, it holds that $c_{1}(N_{\min}) = -2h$  (see \cite[Proposition 5.2]{L3}), $c_{1}(N_{\min})^2 = 4$ so

$$4-  (1 + N_0 + N_1) + N_0 + \frac{N_{1}}{2} + \frac{1}{2} =0.$$
So $N_{1}=7$. It implies that there are four fixed points with weights $\{-1,-1,1,2\}$ and three fixed point with weights $\{-1,-2,1,1\}$. By Lemma \ref{DHgen}, letting $k= b_{4}(X) = \int_{X_{\min}} c_{2}(N_{\min})$:
\begin{equation} 3!DH(-2+x)=
\begin{cases}
3x + 6x^2 + x^3(4-k), \;\; x \in (0,1)\\
3x + 6x^2 + x^3(4-k) + 2(x-1)^2,  \;\; x \in (1,2).
\end{cases}
\end{equation}
In particular, $3!DH(0) = 64 -8k$, but $k \geq 8$, which is a contradiction.
\end{proof}

Next, we prove Theorem \ref{main} in the case that $X_{\max}$ is isolated and there is a fixed curve.
\begin{lemma} \label{nonextcurve}
Suppose that $X$ is a smooth, complex, prime Fano $4$-fold with  $\iota(X) \leq 4$ with a non-trivial $\mathbb{C}^*$-action with $\dim(X_{\min}) = 2$, such that there is a fixed component $\Sigma$ with $\dim(\Sigma) = 1$ and $\lambda_{\Sigma} = 2$. Then the action is FP equivalent to the action on $W_5$ given \cite[Example 4.4]{L3}.
\end{lemma}
\begin{proof}

By Lemma \ref{extremal} have that $X_{\min} = \mathbb{P}^2$. By Lemma \ref{minimumwghts} the weights at $X_{\min}$ are $\{1,1,0,0\}$. By Lemma \ref{extremalhomology} $H_{2}(X,\mathbb{Z}) \cong \mathbb{Z}$, in particular $i_{*}: H_{2}(X_{\min},\mathbb{Z}) \rightarrow H_{2}(X,\mathbb{Z})$ is an isomorphism. By Lemma \ref{maxwghts} the negative weights at $\Sigma$ are both equal to $-1$. Note that all non-extremal fixed components are isolated with $\lambda=2$, and therefore by Lemma \ref{Isolatedweightslemma} the weights are $\{-1,-1,1,1\},\{-1,-1,1,2\},\{-1,-2,1,1\}$. Also by Lemma \ref{dcell} $X^{\mathbb{C}^*} \cap [H(\Sigma),\infty) = \Sigma \cup X_{\max}$. By Lemma \ref{isolemmatwo} the weights at $\Sigma$ are $\{-1,-1,k,0\}$ where $k\leq 3$, we proceed by cases depending on $k$.  Note that by Lemma \ref{dcell} a gradient sphere $S$ with mimimum in $\Sigma$ contains $p_{\max}$ and intersects $\overline{C^{-}(\Sigma)}$ transversely in a point. In particular, $[S]$ generates $H_{2}(X,\mathbb{Z})$ integrally, therefore we have the formula \begin{equation} \label{curveequation}\int_{S}c_{1}(X) = \frac{H(p_{\max}) - H(\Sigma)}{k} = \iota(X). \end{equation} 

 \textit{The case $k=3$}. $H(\Sigma)=-1$ so $\iota(X) =1$ by Lemma \ref{modulo}. By Equation (\ref{curveequation}) $H(p_{\max}) = 2$, but  $H(p_{\max}) \geq 4$, a contradiction.

 \textit{The case $k=2$}.  Suppose that $k=2$, then $H(\Sigma)=0$,by Lemma \ref{modulo}, $\iota(X) \leq 2$. By Lemma \ref{dcell} the isotropy submanifold with weight $2$ intersecting $\Sigma$ contains $p_{\max}$, therefore two of the weights at $p_{\max}$ are even, in particular  $H(p_{\max}) \geq 6$. The inequalities for  $\iota(X)$ and $H(p_{\max})$ together contradict Equation (\ref{curveequation}).

 \textit{The case $k=1$}. The weights at $\Sigma$ are $\{-1,-1,1,0\}$ so $H(\Sigma)=1$. By Lemma \ref{isohighindex} d). the weights at $p_{\max}$ are $\{-1,-1,-1,-1\}$ or  $\{-1,-1,-1,-2\}$. If there is a pair of fixed points $q_1,q_2$ with weights $\{-1,1,1,2\}$ and $\{-1,-2,1,1\}$ then since $H(q_2)=1$ which contradicts Lemma \ref{dcell}, therefore there are no fixed points with weights  $\{-1,-2,1,1\}$  and at most one fixed point with weights $\{-1,-1,1,2\}$.

Therefore if  the weights at $p_{\max}$ are $\{-1,-1,-1,-1\}$  the action is semi-free so  by \cite[Theoem A]{L3} $X \cong W_5$ and the action has the required form. If the weights at $p_{\max}$ are $\{-1,-1,-1,-2\}$ then there is a single fixed point $q$ with weights $\{-1,-1,1,2\}$. In parituclar considering a gradient sphere with maximum on $q$ gives $\iota(X)=1$,  contradicting Equation (\ref{curveequation}).
\end{proof}
Next, we prove Theorem \ref{main} in the case that  $\dim(X_{\min}) = 2$ and there is an extremal curve.
\begin{lemma}
There does not exist smooth, complex, prime Fano $4$-fold $X$ with $\iota(X) \leq 4$ with a non-trivial $\mathbb{C}^*$-action and $\dim(X_{\min}) = 2$, such that there is a fixed component $\Sigma$ with $\dim(\Sigma) = 1$ and $\lambda_{\Sigma} = 3$.  
\end{lemma}
\begin{proof}

By Lemma \ref{extremal} have that $X_{\min} = \mathbb{P}^2$. By Lemma \ref{minimumwghts} the weights at $X_{\min}$ are $\{1,1,0,0\}$.  By Lemma \ref{maxwghts} the weights at $X_{\max} = \Sigma$ are $\{0,-1,-1,-1\}$. Note that by the assumptions all non-extremal fixed components are isolated with $\lambda=2$. By Lemma \ref{indextwoweights} the weights at these points are either $\{-1,-1,1,1\}$, $\{-1,-1,1,2\}$ or $\{-1,-2,1,1\}$. If there are are no fixed points with a weight equal to $\pm2$, then the action is semi-free and therefore excluded by \cite[Theorem A]{L3} and the assumption $\iota(X) \leq 4$. Therefore, we may assume there is a fixed point with weights  $\{-1,-1,1,2\}$ and one with weights $\{-1,-2,1,1\}$. The corresponding isotropy sphere $S$ with weight $2$ satisfies $\int_{S} c_1(X) =1$, therefore $\iota(X)=1$. In particular $c_{1}(N_{\min}) =-2h$, and $c_{1}(N_{\max}) = -h$ where $h$ denotes the hyperplane class (see \cite[Proposition 5.2]{L3}). Let $N_{0}$ denote the number of fixed points with weights $\{-1,-1,1,1\}$ and $N_{1}$ the total number of points with weights either $\{-1,-1,1,2\}$ or $\{-1,-2,1,1\}$. By localization of Betti numbers it holds that $b_{4}(X) = 1 + N_0 + N_1$. Considering the ABBV localiztion formula applied to the class $1$ gives,
 
$$c_{1}(N_{\min})^2 - c_{2}(N_{\min}) - c_{1}(N_{\max})  + N_{0} + \frac{N_{1}}{2} = 0.$$

Subsitituting the above expressions for $c_{1}(N_{\min/\max})$, gives:
$$4 - (1+ N_0 + N_1) + 1  + N_{0} + \frac{N_{1}}{2} = 0.$$
Yielding $4 - \frac{N_1}{2} = 0$, therefore $N_1=8$, in particular $b_{4}(X)\geq 9$. By Lemma \ref{DHgen}, letting $k=b_{4}(X)$: 
\begin{equation} 3!DH(-2+x)=
\begin{cases}
3x + 6x^2 + x^3(4-k), \;\; x \in (0,1)\\
3x + 6x^2 + x^3(4-k) + 2(x-1)^2  \;\; x \in (1,2).
\end{cases}
\end{equation}
In particular $3!DH(0) = 64 -8k$, but $k > 8$, which is a contradiction.\end{proof}
\subsection{Two extremal surfaces}
We have proved Theorem \ref{main} when $\dim(X_{\min}) = 2$, $\dim(X_{\max}) < 2$, it remains finally to prove it when $\dim(X_{\min}) = \dim(X_{\max}) = 2$.
\begin{lemma} \label{twocomp}
Let $X$ be a smooth, complex, prime Fano $4$-fold with $\iota(X) \leq 4$ with a non-trivial $\mathbb{C}^*$-action and $\dim(X_{\min})  = \dim(X_{\max}) =  2$. Then either \begin{itemize} \item[a)] $X \cong V_{14}$ and the action is FP equivalent to \cite[Example 4.12]{L3}. \item[b).] $\iota(X)=1$, $b_{4}(X)=14,$ $\int_{X} c_{1}^4 = 86$. $X^{\mathbb{C}^*} = \Pi_1,\Pi_2 \cup \{p_{1},\ldots,p_{6}, q_{1},\ldots, q_{6} \}$. Where $\Pi_{i}$ are planes and weights at $p_{i}$ are $\{-1,-1,1,2\}$ and the weights at $q_{i}$  $\{-1,-2,1,1\}$. For each $i=1,\ldots, 6$, $p_i $ and $q_i$ are contained in an invariant line  $L_{i}$ with generic stabilizer $\mathbb{Z}_2$, i.e. $X^{\mathbb{Z}_2} = \Pi_{1} \cup \Pi_{2} \cup L_{1} \cup \ldots \cup L_{6}$.  \end{itemize}
\end{lemma}
\begin{proof} 

By Lemma \ref{extremal} have that $X_{\min} =X_{\max}= \mathbb{P}^2$. By Lemma \ref{minimumwghts} the weights at $X_{\min}$ are $\{1,1,0,0\}$. By Lemma \ref{maxwghts} the weights at $X_{\max}$ are $\{-1,-1,0,0\}$. By  localization every non-extremal fixed component is isolated with $\lambda=2$ and by Lemma \ref{indextwoweights} the weights at all fixed points with index $2$ are either $\{-1,-1,1,1\}$, $\{-1,-1,1,2\}$ or $\{-1,-2,1,1\}$.  Let $N_0$ denote the number of points with weights $\{-1,-1,1,1\}$ and $N_{1}$ the number of points such that the moduli of the weights are $\{1,1,1,2\}$. Localization of Betti numbers gives $b_{4}(X) = 2 + N_{0} + N_{1}$. If $N_{1}=0,$ then the action is semi-free so by \cite[Theorem A]{L3} $X \cong V_{14}$ and the action has the required form. If $N_{1}>0$, a corresponding isotropy sphere with weight $2$ has area $1$, therefore $\iota(X)=1$ and so $c_{1}(N_{\min}) = -2h$ and $c_{1}(N_{\max}) = -2h$  (see \cite[Proposition 5.2]{L3}).

Applying ABBV to the class $1$, gives $$c_{1}(N_{\min})^2 - c_2(N_{\min}) +  c_{1}(N_{\max})^2 - c_2(N_{\max}) + N_0 + \frac{N_1}{2} = 0.$$
By assumption $c_{1}(N_{\min})^2  = c_{1}(N_{\min})^2  = 4$ and $c_{2}(N_{\min}) + c_{2}(N_{\max}) =b_{4}(X) =  2 + N_0 + N_1.$  Therefore $$8 - (2 + N_0 + N_1)+ N_0 + \frac{N_1}{2} = 0.$$ Giving $N_1=12,$ therefore there are six points with weights  $\{-1,-1,1,2\}$ and $\{-1,-2,1,1\}$ respectively, and six isotropy spheres with weight $2$ and $b_{4}(X) = 14 + N_0$.

Let $c_{2}(N_{\min}) = k_{\min}h^2$, since there are $6$ fixed points on level $-1$ with weights $\{1,2,-1,-1\}$, Lemma \ref{DHgen} gives \begin{equation} 3!DH(-2+x) =  \begin{cases}  3x + 6x^2 + x^3(4-k_{\min}), \;\; x \in (0,1) \\  
3x + 6x^2 + x^3(4-k_{\min}) + 3(x-1)^3, \;\; x \in (1,2)  \end{cases}\end{equation} Therefore $3!DH(0) = 65 - 8k_{\min}$ implying $k_{\min} \leq 8$. Similarly $k_{\max} \leq 8$ and by continuity of $DH$ and the above formula at $0$, $k_{\min} = k_{\max}$. Since $k_{\min}+k_{\max} = b_{4}(X) \geq 14$, we have that $7 = k_{\min} = k_{\max} $ or $8 = k_{\min} = k_{\max}$.

In the first case $b_{4}(X) = 14$, $\int_{X} c_{1}^4 = 86$. In this case, $N_0 = 0$ and the Duistermaat-Heckman function is: \begin{equation} 3!DH(-2+x) =  \begin{cases}  3x + 6x^2 -3 x^3, \;\; x \in (0,1) \\  
3x + 6x^2  -3x^3 + 3(x-1)^3, \;\; x \in (1,2)  \end{cases}\end{equation} therefore $$\int_{X}c_{1}(X)^4 = 4 \int_{0}^{4} 3!DH(-2+x) =  8 \int_{0}^{2} 3!DH(-2+x) = 86.$$

In the second case $b_{4}(X) = 16$,\begin{equation} 3!DH(-2+x) =  \begin{cases}  3x + 6x^2 -4 x^3, \;\; x \in (0,1) \\  
3x + 6x^2  -4x^3 + 3(x-1)^3, \;\; x \in (1,2)  \end{cases}\end{equation}
Therefore since $N_0=2$ the Duistermaat-Heckman function on level $x \in (2,3)$ is hypothetically  $3x + 6x^2  -4x^3 + 3(x-1)^3 + 2(x-2)^3$, which is negative for some points on $(2,3)$ a contradiction.
\end{proof}
\subsection{Concluding the proof of Theorem \ref{main}}
The main result is now proven.

\begin{theorem}  \label{mainbodymain}
Let $X$ be a smooth, complex, prime Fano $4$-fold, with an effective $\mathbb{C}^*$-action, such that there is a component $F \subset X^{\mathbb{C}^*}$ with $\dim(F) \geq 2$. Then one of the following cases occurs:
\begin{itemize}
\item[a).] $X = \mathbb{P}^4$ the action is FP-equiv. to an action from Example \ref{linearexample}.
\item[b).] $X = Q^4$ the action is FP-equiv. to an action from \cite[Example 4.2]{L3} or  \cite[Example 4.11]{L3}.
\item[c).] $X= W_5$ the action is FP-equiv. to an action from \cite[Example 4.4]{L3}.
\item[d).] $X= V_{14}$ the action is FP-equiv. to an action from \cite[Example 4.12]{L3}.
\item[e).]  $\iota(X)=1$, $b_{4}(X)=14,$ $\int_{X} c_{1}^4 = 86$. $X^{\mathbb{C}^*} = \Pi_1,\Pi_2 \cup \{p_{1},\ldots,p_{6}, q_{1},\ldots, q_{6} \}$. Where $\Pi_{i}$ are planes and weights at $p_{i}$ are $\{-1,-1,1,2\}$ and the weights at $q_{i}$  $\{-1,-2,1,1\}$. For each $i=1,\ldots, 6$, $p_i $ and $q_i$ are contained in an invariant line  $L_{i}$ with generic stabilizer $\mathbb{Z}_2$, i.e. $X^{\mathbb{Z}_2} = \Pi_{1} \cup \Pi_{2} \cup L_{1} \cup \ldots \cup L_{6}$. 
\end{itemize}
\end{theorem}
\begin{proof} Let $X$ be a smooth, complex, prime Fano $4$-fold, with an effective $\mathbb{C}^*$-action, such that there is a component $F \subset X^{\mathbb{C}^*}$ with $\dim(F) \geq 2$. If $\iota(X) \geq 5$, then $X = \mathbb{P}^4$ by the Kobayashi-Ochiai theorem, and the statement follows from Lemma \ref{projectiveaction}.

Therefore, we may assume $\iota(X) \leq 4$. If $\dim(F)=3$, then the statement holds by Lemma \ref{fixdiv}. If $\dim(F)=2$, let $S = F$, if $S$ is non-extremal then the statement holds by Lemma \ref{nonext}. If $S$ is extremal then without loss of generality $S = X_{\min}$. If $\dim(X_{\max}) = 2$, then the statement holds from Lemma \ref{twocomp}. If $\dim(X_{\max}) = 1$, then the statement holds from Lemma \ref{maxcurve}.  If $\dim(X_{\max}) = 0$, and there is no fixed component with dimension $1$ then the statement follows from Lemma \ref{maxcurve} and if there is such a fixed component then the statement follows from Lemma \ref{nonextcurve}. \end{proof}

Theorem \ref{main} leaves the following question:

\begin{question}
Is there a Fano 4-fold $X$ with a $\mathbb{C}^*$ action as in e).?   \end{question}

To the author's knowledge there are $35$  known  families of smooth, complex, prime Fano $4$-folds with $\iota(X)=1$\cite[Remark 3.1]{Fr}, constructed in \cite{Fr,Kue,Q}. One checks that amongst these $35$ families there is no family with anticanonical degree $86$.  It follows from the proof of Theorem \ref{main} that case e). furnishes at most one FP-equivelance class.  
\section{An approach to the general case}
In \cite[Section 3]{L3} a connection between Question \ref{ques} and the isotropy submanifold $X^{\mathbb{Z}_2}$ was established. Let $X$ be a smooth, complex, prime Fano $4$-fold with a non-trivial $\mathbb{C}^*$-action, then $$b_{4}(X) = \sigma(X^{\mathbb{Z}_2} \cap X^{\mathbb{Z}_2}).$$ Components of $X^{\mathbb{Z}_2}$ contributing to the right hand side are either $2$ or $3$ dimensional and are either fixed pointwise or not. In this paper, we have essentialy dealt with three out these four possibilities. If there is a component of $X^{\mathbb{Z}_2}$ of dimension $3$ then Lemma \ref{invhpsu} gives that $\iota(X) \geq 2$, therefore the problem is complete up to understanding automorphism groups of fourfolds in the families $V_{12},V_{14},V_{16}$. For $V_{18}$ this was completed in \cite{PZ}. 

 If there is a $2$-dimensional component of $X^{\mathbb{Z}_2}$ fixed pointwise then Theorem \ref{main} gives a classification of up to the unrealized case e). Therefore, we can assume that there are $\mathbb{C}^*$-invariant Hirzebruch surfaces $S_1,\ldots,S_{k} \subset X^{\mathbb{Z}_2}$, on which $\mathbb{C}^*$ acts non-trivially, and the equation simplifies to $$b_{4}(X) = \sum_{i=1}^{k} S_i \cdot S_i. $$ 
An approach to Question \ref{main} that we aim to pursue in future work, is to use positivity in neighbourhoods of these isotropy components to restrict the action locally as has been done in this paper for fixed components.

Department of Mathematics Education, Sungkyunkwan University, Seoul, Republic of Korea.\\

\noindent Email: 20260280@skku.edu.

\end{document}